\documentclass[12pt]{article}
\usepackage{amssymb, amsmath, amsfonts,amsthm,hyperref}
\usepackage{bm}

\long\def\nodo#1{{}}

\newtheorem{theorem}{Theorem}[section]
\newtheorem{proposition}[theorem]{Proposition}

\theoremstyle{definition}

\begin{document}
\begin{center}
  {\Large Normal ordering of $\exp\left(\lambda(\sum_i x_i F_i+G)\right)$}

  {\sc Zoran \v{S}koda}
\end{center}

If $\lambda$ is a central indeterminate, $\mathcal{S}$ a commutative subalgebra of an associative algebra $\mathcal{A}$ over the rationals $\mathbb{Q}$, $x_1,\ldots,x_n\in\mathcal{A}$ mutually commuting elements such that the commutators $D_i = [-,x_i]$ restrict to derivations $\mathcal{S}\to\mathcal{S}$, then for any $F_1,\ldots,F_n,G\in\mathcal{S}$
$$
\exp\left(\lambda\left(\sum_{i=1}^n x_i F_i + G\right)\right) =
\left(\sum_{s_1,\ldots,s_n=0}^\infty \frac{x_1^{s_1}\cdots x_n^{s_n}\alpha_1^{s_1}\cdots\alpha_n^{s_n}}{s_1!\cdots s_n!}\right) C
$$
holds in $\mathcal{A}[[\lambda]]$,
where $\alpha_i = \sum_{l=1}^\infty \frac{\lambda^l}{l!}\left(\sum_{j=1}^n F_j D_j\right)^{l-1}F_i\in\mathcal{S}[[\lambda]]$ does not depend on $G$, and $C\in\mathcal{S}[[\lambda]]$ is invertible and depends explicitly on $F_1,\ldots,F_n$ and $G$.

\section{Introduction}

In a previous work~\cite{exp} we proved that if $\lambda$ is a formal central indeterminate, $\mathcal{S}$ a commutative subalgebra of an associative algebra $\mathcal{A}$ over the rationals $\mathbb{Q}$, $x_1,\ldots,x_n\in\mathcal{A}$ mutually commuting elements such that the commutators $D_i = [-,x_i]$ restrict-corestrict to derivations $\mathcal{S}\to\mathcal{S}$, then for any $F_1,\ldots,F_n\in\mathcal{S}$
$$
\exp\left(\lambda\sum_{i=1}^n x_i F_i\right) = \sum_{s_1,\ldots,s_n=0}^\infty \frac{x_1^{s_1}\cdots x_n^{s_n}\alpha_1^{s_1}\cdots\alpha_n^{s_n}}{s_1!\cdots s_n!}
$$
holds in $\mathcal{A}[[\lambda]]$,
where $\alpha_i = \sum_{l=1}^\infty \frac{\lambda^l}{l!}\left(\sum_{j=1}^n F_j D_j\right)^{l-1}F_i\in\mathcal{S}[[\lambda]]$.
In main applications, $\mathcal{A}$ is the $n$-th Weyl algebra, but in general the derivatives $D_i$ may be highly nonlinear in generators of $\mathcal{S}$. In~\cite{exp} two methods for such normal orderings of exponentials were studied: one based on recursions on (multi)sequences of coefficients on the right of multivariate powers of $x_1,\ldots,x_n$ and the other based on formal differential equations. Formal differential equations extended to $G\neq 0$ have already been sketched in the Appendix to~\cite{herm} and applied since in other works. In the present work we extend the direct method based on recursion. Normal orderings of related formal expressions including exponentials were studied in~\cite{lepowUnif,flajolet,MansSchork}. In noncommutative geometry applications, like in~\cite{herm}, one often considers realizations of noncommutative coordinates $\hat{x}_i$ via commutative coordinates $x_i$ which are linear or affine in $x$ and use formal power series in partial derivatives. However, consider  (see e.g.\ Section~2 in~\cite{halg}) an antiautomorphism of Weyl algebra to interchange coordinates and derivatives and then one has linear differential operators of first order with formal power series coefficients. For example, on a Lie group one can consider formal vector fields which are the case $G=0$ which give examples of realizations~\cite{Durov}. Kontsevich quantization in Lie algebra case involves corrections related to Duflo map which lead to nontrivial $C$, however (\cite{FreidelMajid}), which geometrically means that one has realizations by a first order differential operator which is not just a vector field.

\section{One variable case}

To avoid convergence issues, let us introduce a central parameter $\lambda$. We want to polarize the operator $\exp(\lambda (x F + G))$.

Let $A_{s,l}$, be a double sequence defined as follows:
the initial conditions are $A_{s,l} = 0$ unless $0\leq s\leq l$
and $A_{0,0} = 1$ 
and the basic recursion is
\begin{equation}\label{eq:recA1}
A_{s,l+1} = F (D(A_{s,l}) + A_{s-1,l}) + A_{s,l} G
\end{equation}
holds for $l\geq 0$. It follows immediately that $A_{l,l} = F^l$.

\begin{theorem} $\exp(\lambda (x F + G)) = \sum_{s=0}^\infty \frac{x^s \alpha^s}{s!} C$ where $C = \sum_{l = 0}^\infty \frac{\lambda^l A_{0,l}}{l!}$
  and $\alpha = \frac{1}{C}\sum_{l = 0}^\infty \frac{\lambda^l A_{1,l}}{l!}$.
\end{theorem}

{\em Sketch of the proof.} Pushing $x$ to the left in each noncommutative monomial in $x$ and in elements in $\mathcal{S}$ by commutation
may give extra terms only with lower power in $x$,
hence $(x F + G)^l = \sum_{s=0}^l x^s B_{s,l}$ for some $B_{s,l}$.
Clearly, $B_{l,l} = F^l$. To obtain the recursive relation, we expand
$$
(x F + G)^{l+1} = \sum_{s=0}^l x^s B_{s,l} (x F + G).
$$
Commuting $B_{s,l}$ and $x$ on the right-hand side we get
$$
\sum_{s=0}^{l+1} x^s B_{s,l+1} = \sum_{s=0}^l (x^{s+1} B_{s,l} F + x^s D (B_{s,l})F+
x^s B_{s,l} G),
$$
and after the renaming of the indices a direct comparison shows that the recursion relation for $A$ is satisfied by $B$.
Extending $B$ by zero to the values of $s,l$ outside of the range
$0\leq s\leq l$
(matching with the initial conditions for $A$) we see that $A=B$ and
$$
exp(\lambda (x F + G)) = \sum_{l=0}^\infty \frac{\lambda^l}{l!}  (x F + G)^l = \sum_{s,l=0}^\infty\frac{\lambda^l}{l!} x^s A_{s,l}
$$

Let $C_s = \sum_l \lambda^l A_{s,l}/l!$ be the coefficient of $x^s$,
so that $C = C_0$ and $\alpha = C_1/C_0$. To show that
$C_s = C\alpha^s/s!$, it suffices by induction on $s$ to prove that
$$
C_1 C_{s-1} = s\, C_0 C_s, \qquad s\geq 1.
$$
This translates into the induction step condition
\begin{equation}\label{eq:indstep}
\sum_{r_1+r_2 = l} \frac{A_{1,r_1}}{r_1!}\frac{A_{s-1,r_2}}{r_2!}
= s\sum_{l_1+l_2 = l} \frac{A_{0,l_1}}{l_1!}\frac{A_{s,l_2}}{l_2!}
\end{equation}
For $l = 0$ and $s>0$ both sides vanish.
If the condition~\eqref{eq:indstep} is true for some $l$ and all $s\geq 1$,
let us prove it for $l+1$. We can apply derivative $D$ to the identity,
multiply by $F$ and use the Leibniz rule for $D$, obtaining

$$
\sum_{r_1+r_2 = l} \frac{F D(A_{1,r_1}) A_{s-1,r_2} + 
  F A_{1,r_1} D(A_{s-1,r_2})}{r_1! r_2!} =
$$
$$
=
s \sum_{l_1+l_2 = l} \frac{F D(A_{0,l_1}) A_{s,l_2}+ F A_{0,l_1} D(A_{s,l_2})}{l_1! l_2!}
$$

hence

$$
\sum_{r_1+r_2 = l} \frac{(A_{1,r_1+1}- F A_{0,r_1} - A _{1,r_1} G) A_{s-1,r_2} + 
A_{1,r_1} (A_{s-1,r_2+1}- F A_{s-2,r_2} - A_{s-1,r_2} G)}{r_1! r_2!} = 
$$
$$
= s\sum_{l_1+l_2 = l} \frac{(A_{0,l_1+1} -A_{0,l_1}G) A_{s,l_2}+ A_{0,l_1} (A_{s,l_2+1}- F A_{s-1,l_2} - A_{s,l_2} G)}{l_1! l_2!}
$$

By the induction hypothesis for $l$, all the terms containing $G$ clearly cancel. Similarly, the terms with $F$: $s F A_{0,r_1} A_{s-1,r_2}$ splits into the sum of $(s-1)A_{0,r_1} A_{s-1,r_2}$ and $A_{0,r_1} A_{s-1,r_2}$; the first cancels with the corresponding term on the LHS by the hypothesis at $s-1$ and the other term with a term which is identical after renaming indices. The remaining terms multiply by $l!$. One is left with the identity
$$
\sum_{r_1+r_2 = l} \frac{l!}{r_1! r_2!} (A_{1,r_1+1} A_{s-1,r_2} + A_{1,r_1} A_{s-1,r_2+1})
= s\sum_{l_1+l_2 = l} \frac{l!}{l_1! l_2!} (A_{0,l_1+1} A_{s,l_2} + A_{0,l_1} A_{s,l_2+1})
$$
Rename the indices so that the two summands on each side have identical labels:
$$
\sum_{r_1+r_2 = l+1} \left(\frac{l!}{(r_1-1)! r_2!}
+\frac{l!}{r_1! (r_2-1)!}\right) A_{1,r_1} A_{s-1,r_2}
$$
$$
= s\sum_{l_1+l_2 = l+1} \left(\frac{l!}{(l_1-1)! l_2!}
+\frac{l!}{l_1! (l_2-1)!}\right) A_{0,l_1} A_{s,l_2}
$$
hence by the Pascal triangle we get the identity we needed to prove. 

\section{Several variables}

In several variables, the analogous recursion is the following:
we deal with multisequence $A_{s_1,\ldots,s_n,l}\in S$ with $A_{0,\ldots,0,0} = 1$
and recursive relation
\begin{equation}
\label{eq:recn}
A_{s_1,\ldots,s_n,\,l+1} =
\sum_{j=1}^n F_j\left(D_j(A_{s_1,\ldots,s_n,l})+A_{s_1,\ldots,s_j-1,\ldots,s_n,l}\right) + G\,A_{s_1,\ldots,s_n,l}
\end{equation}
for $l\geq 0$ and $s_i\in\mathbb{N}_0$. As in the single variable case, the right-hand side uses only second index $l$. The initial conditions are
 $A_{s_1,\ldots,s_n,l}=0$ unless $s_i\geq 0$,
$l\geq 0$ and $\sum_i s_i\leq l$.
One works with multiindices $(\mathbf{s},l) = (s_1,\ldots,s_n,l)$ and
$\mathbf{e}_i = (0,\ldots,0,1,0,\ldots,0)$ with $1$ in the $i$-th place.
Then $\alpha_i=C^{-1}\sum_{l\geq 1}A_{\mathbf{e}_i,l}\lambda^l/l!$, $C = \sum_{l=0}^\infty A_{\bm{0},l}\lambda^l/l!$ and
\begin{equation}\label{eq:main}
\exp\left(\lambda\left(\sum_{i=1}^n x_i F_i + G\right)\right) =
\left(\sum_{s_1,\ldots,s_n=0}^\infty \frac{x_1^{s_1}\cdots x_n^{s_n}\alpha_1^{s_1}\cdots\alpha_n^{s_n}}{s_1!\cdots s_n!}\right) C
\end{equation}

The proof goes the same way, as in the one variable case, proving that the expansion
\begin{equation}
\label{eq:powern}
\left(\sum_{i=1}^n x_i F_i+G\right)^l=\sum_{s_1+\ldots+s_n\leq l} x^{s_1}_1\cdots x^{s_n}_n A_{s_1,\ldots,s_n,l}
\end{equation}
corresponds to the multivariable recursion formula with stated initial conditions. 

Let $C_{\mathbf{s}}=\sum_l \lambda^l A_{\mathbf{s},l}/l!$, so that $C=C_{\mathbf{0}}$ and
$\alpha_i=C_{\bm{0}}^{-1}C_{\mathbf{e}_i}$. It suffices to show that
$$
C_{\mathbf{e}_i}C_{\mathbf{s}-\mathbf{e}_i}=s_i\,C_{\bm{0}}C_{\mathbf{s}},\qquad s_i\geq 1,
$$
since then $C_{\mathbf{s}}=C\frac{\alpha^{\mathbf{s}}}{\mathbf{s}!}:=C\frac{\alpha_1^{s_1}\cdots\alpha_n^{s_n}}{s_1!\cdots s_n!}$ by induction on $s_1+\ldots+s_n$.
By~(\ref{eq:recn}),
$$
\partial_\lambda C_s=\left(\sum_{j=1}^n F_j D_j +G\right)C_s+\sum_{j=1}^n F_jC_{\mathbf{s}-\mathbf{e}_j},
$$
where $C_{\mathbf{s}}=0$ if some $s_j<0$. We use induction on the degree
in $\lambda$, for all $i$ and $\mathbf{s}$ at once. Both sides vanish at
$\lambda=0$. In the derivative of their difference, the terms
with $\sum_j F_j D_j$ and $G$ vanish up to the given degree by the hypothesis,
and the remaining terms are
$$
F_iC_{\bm{0}}C_{\mathbf{s}-\mathbf{e}_i}+\sum_j F_jC_{\mathbf{e}_i}C_{\mathbf{s}-\mathbf{e}_i-\mathbf{e}_j}
-s_i\sum_j F_jC_{\bm{0}}C_{\mathbf{s}-\mathbf{e}_j}.
$$
By the hypothesis at $\mathbf{s}-\mathbf{e}_j$,
$C_{\mathbf{e}_i}C_{\mathbf{s}-\mathbf{e}_i-\mathbf{e}_j}=(s_i-\delta_{ij})C_{\bm{0}}C_{\mathbf{s}-\mathbf{e}_j}$,
so this expression vanishes.

Finally, substituting $C_{\mathbf{e}_i}=C\alpha_i$ into the differential equation gives $\partial_\lambda\alpha_i=\sum_j F_j D_j(\alpha_i)+F_i$ with
$\alpha_i|_{\lambda=0}=0$, hence
$\alpha_i=\sum_{l\geq 1}\frac{\lambda^l}{l!}\left(\sum_{j=1}^n F_j D_j\right)^{l-1}F_i$,
independently of $G$. 
 
 \section{Some examples for the Weyl algebras}

 Hermite polynomials have alternating sign nonzero coefficients among the powers which differ by 2. Explicitly, in the version with the unit coefficient in front of the highest power, which Wikipedia calls ``statistician's version'', 
\begin{equation}
\label{eq:Hdef}
He_m(y) =
\sum_{j=0}^{\lfloor m/2\rfloor}
\frac{(-1)^j m!}{j!\,(m-2j)!\,2^j}\,y^{m-2j}.
\end{equation}
We can remove $(-1)^j$ by taking $\tilde{H}_m(y) = i^{-m} He_m(iy)$ and then
\begin{equation}
\label{eq:Htildedef}
\tilde{H}_m(y) =
\sum_{j=0}^{\lfloor m/2\rfloor}
\frac{m!}{j!\,(m-2j)!\,2^j}\,y^{m-2j}.
\end{equation}
The recursive relation for Hermite polynomials, then gives
\begin{equation}\label{eq:recursiontH}
\tilde{H}_{m+1}(y)=y \tilde{H}_m(y)+m\,\tilde{H}_{m-1}(y)
\end{equation}
which can easily be checked directly from~(\ref{eq:Htildedef}) without knowledge of ordinary Hermite polynomials.
Similarly, for the derivative, $\tilde{H}_q'=q \tilde{H}_{q-1}$ and
$\tilde{H}_{m+1}=y\tilde{H}_m+\tilde{H}_m'$.

\begin{proposition}
\label{prop:AHermite}
For $F=1$, $G=y$ and $D=d/dy$, and for $0\leq s\leq l$,
\begin{equation}
\label{eq:AHermite}
A_{s,l}=\binom{l}{s} \tilde{H}_{l-s}(y).
\end{equation}
\end{proposition}

\begin{proof}
  The proof is by induction on $l$.
For $l=0$ one has $A_{0,0}=1=\tilde{H}_0$. Assume the formula at a
fixed $l$, for every $s$. The recursion~(\ref{eq:recA1}) with $F=1$ and $G=y$
reads $A_{s,l+1}=D(A_{s,l})+A_{s-1,l}+y\,A_{s,l}$.

If $s=0$, then $A_{-1,l}=0$ and the inductive hypothesis gives
$A_{0,l+1}=\tilde{H}_l'+y \tilde{H}_l=\tilde{H}_{l+1}$, as required.

If $1\leq s\leq l$, the inductive hypothesis
and $\tilde{H}_q'=q\tilde{H}_{q-1}$ give
\begin{align*}
A_{s,l+1}&=\binom{l}{s} \tilde{H}_{l-s}'+\binom{l}{s-1}\tilde{H}_{l-s+1}+y\binom{l}{s}\tilde{H}_{l-s}\\&=
\binom{l}{s}\left(y \tilde{H}_{l-s}+\tilde{H}_{l-s}'\right)
+\binom{l}{s-1} \tilde{H}_{l+1-s}\\&=
\binom{l}{s} \tilde{H}_{l+1-s}+\binom{l}{s-1} \tilde{H}_{l+1-s}
=\binom{l+1}{s} \tilde{H}_{l+1-s}.
\end{align*}
If $s=l+1$, the same recursion yields
$A_{l+1,\,l+1}=A_{l,l}=1$, while $\binom{l+1}{l+1}\tilde{H}_0=1$. The identity
$\tilde{H}_{q+1}=y \tilde{H}_q+\tilde{H}_q'$ was used for $q=l-s\geq 0$, including $q=0$, where $\tilde{H}_0'=0$ and $\tilde{H}_1=y$.
\end{proof}

This case of $F$ and $G$ corresponds to the normal ordering of $\exp(\lambda(x+\partial))$ (here $y$ plays the role of $\partial=\partial/\partial x$,
so that $x$ acts on $\mathcal{S}$ as $-d/dy$).

By Proposition~\ref{prop:AHermite} and the exponential formula,
$$
\sum_{l\geq s}A_{s,l}\frac{\lambda^l}{l!}=
\sum_{m\geq 0}\binom{m+s}{s}\tilde{H}_m(y)\,\frac{\lambda^{m+s}}{(m+s)!}=
\frac{\lambda^s}{s!}\sum_{m\geq 0}\tilde{H}_m(y)\frac{\lambda^m}{m!},
$$
where $m=l-s$. Insert~(\ref{eq:Htildedef}):
\begin{align*}
\sum_{m\geq 0}\tilde{H}_m(y)\frac{\lambda^m}{m!}
&=\sum_{m\geq 0}\sum_{j=0}^{\lfloor m/2\rfloor}\frac{\lambda^m\,y^{m-2j}}{j!\,(m-2j)!\,2^j}.
\end{align*}
The change of index $q=m-2j$, with $q\geq 0$ and $j\geq 0$ independent, is
finite in each degree and gives
$$
\sum_{q\geq 0}\sum_{j\geq 0}\frac{(\lambda y)^q}{q!}\cdot\frac{(\lambda^2/2)^j}{j!}=\exp(\lambda y)\,\exp\left(\frac{\lambda^2}{2}\right).
$$
Hence $C=\exp(\lambda^2/2)\exp(\lambda y)$. Thus $\alpha=\lambda$ and
$$\exp\left(\lambda(x+y)\right)=
\left(\sum_{s\geq 0}\frac{x^s\lambda^s}{s!}\right)C=
\exp(\lambda x)\cdot\exp\Bigl(\frac{\lambda^2}{2}\Bigr)\cdot\exp(\lambda y),
$$
because $\lambda$ is central. Substituting the operator
$\partial$ for the symbol $y$ gives
$$
\exp\left(\lambda(x+\partial)\right) = \exp(\lambda x)\exp(\lambda^2/2)\exp(\lambda\partial).
$$

We use central parameter $k$ to make sense of the action on formal power series (similarly to methods in~\cite{exp}). Since $\partial\,e^{kx}=k\,e^{kx}$, $\exp(\lambda\partial)\,e^{kx}=e^{\lambda k}e^{kx}$,
$$
\exp\left(\lambda(x+\partial)\right)e^{k x} = \exp\left(\frac{\lambda^2}{2}+\lambda k\right)\exp\left( (k+\lambda)x\right).
$$

In the next example, take a number $c\in\mathbb{Q}$ and $\partial = d/dx$.

\begin{equation}
\label{eq:EulerAction}
\exp\left(\lambda(x+c)\partial\right)\,e^{kx} =
\exp\left(kc(e^{\lambda}-1)\right)\exp\left(k e^{\lambda} x\right).
\end{equation}
Thus for our theorem with $F=\partial$ and $G=c\partial$, we have explicitly
\begin{equation}
\label{eq:EulerSeries}
\alpha=(e^{\lambda}-1)\,\partial,
\qquad
C=\exp\left(c(e^{\lambda}-1)\,\partial\right),
\end{equation}
and therefore
\begin{equation}
\label{eq:EulerOperator}
\exp\left(\lambda(x+c)\partial\right)=
\left(\sum_{s\geq 0}\frac{x^s}{s!}\left((e^{\lambda}-1)\partial\right)^s
\right) \exp\left(c(e^{\lambda}-1)\,\partial\right).
\end{equation}

\nodo{
$$
\sum_{q\geq 0}\sum_{j\geq 0}\frac{(\lambda y)^q}{q!}\cdot\frac{(\lambda^2/2)^j}{j!} = \exp(\lambda y)\,\exp\left(\frac{\lambda^2}{2}\right).
$$

$$
\exp\left(\lambda(x+y)\right)=
\left(\sum_{s\geq 0}\frac{x^s\lambda^s}{s!}\right)C=
\exp(\lambda x)\cdot\exp\left(\frac{\lambda^2}{2}\right)\cdot\exp(\lambda y)
$$
}

More generally, in the $n$-th Weyl algebra generated by $x_1,\ldots,x_n,\partial_1,\ldots,\partial_n$ and $S = \langle\partial_1,\ldots,\partial_n\rangle$ we can consider the case $F_i = \partial_i$, $G = \sum_j c_j\partial_j$. Then

\begin{equation}
\exp\left(\lambda\sum_{i=1}^n (x_i+c_i)\partial_i\right)
\,e^{k\cdot x} =
\exp\left(\sum_{i=1}^n k_i c_i(e^{\lambda}-1)\right)
\,
\exp\left(\sum_{i=1}^n k_i e^{\lambda}\,x_i\right).
\end{equation}


\begin{thebibliography}{99}
  \footnotesize{
\bibitem{lepowUnif}
{\sc K. Barron, Yi-Zhi Huang, J. Lepowsky}, {\em Factorization of
formal exponentials and uniformization}, J. Algebra {\bf 228}
(2000), no. 2, 551--579.
\bibitem{flajolet}
{\sc P. Blasiak, P. Flajolet}, {\em Combinatorial models of
creation-annihilation}, Seminaire Lotharingien de Combinatoire 65,
Art. B65c (2011), \href{https://arxiv.org/abs/1010.0354}{arXiv:1010.0354}
\bibitem{FreidelMajid}
{\sc L. Freidel, S. Majid}, {\em Noncommutative harmonic analysis,
sampling theory and the Duflo map in $2+1$ quantum gravity},
Class. Quantum Gravity {\bf 25} (2008), no. 4, 045006
\bibitem{herm}
{\sc D. Kova\v{c}evi\'c, S. Meljanac, A. Samsarov, Z. \v{S}koda}, 
{\em Hermitian realizations of kappa-Minkowski spacetime}, Int. J. Mod. Phys. A 30 (2015) 1550019, 1--26; \href{https://arxiv.org/abs/1307.5772}{arXiv:1307.5772}
\bibitem{Durov}
{\sc N. Durov, S. Meljanac, A. Samsarov, Z. \v{S}koda}, 
{\em A universal formula for representing Lie algebra generators as formal power series with coefficients in the Weyl algebra}, Journal of Algebra 309:1, 
318--359 (2007) \href{https://arxiv.org/abs/math/0604096}{math.RT/0604096}.
\bibitem{MansSchork}
{\sc Toufik Mansour, Matthias Schork}, {\em Commutation relations, normal ordering and Stirling numbers}, Chapman and Hall, CRC 2015
\bibitem{halg}
{\sc S. Meljanac, Z. \v{S}koda, M. Stoji\'c}, {\em Lie algebra type noncommutative phase spaces are Hopf algebroids}, Lett. Math. Phys. 107:3, 475--503 (2017)
\bibitem{exp}
{\sc S. Meljanac, D. Svrtan, Z. \v{S}koda}, {\em Exponential formulas and
Lie algebra type noncommutative spaces}, SIGMA 8 (2012), 013; 1-15, \href{https://arxiv.org/abs/1006.0478}{arXiv:1006.0478} 
}
\end{thebibliography}
\end{document}